\documentclass[10pt, a4paper, reqno]{amsart}
\usepackage[utf8]{inputenc}
\usepackage{amsmath,amsthm,amssymb}
\numberwithin{equation}{section}
\newcommand\NN{\mathbb{N}}
\newcommand\ZZ{\mathbb{Z}}
\newcommand\Sc{\mathcal{S}}
\newcommand\bs{\mathbf{s}}
\newcommand\bu{\mathbf{u}}
\newcommand\bx{\mathbf{x}}
\newcommand\by{\mathbf{y}}
\newcommand\beps{\boldsymbol{\epsilon}}

\theoremstyle{plain}
\newtheorem{theorem}{Theorem}
\newtheorem{prop}[theorem]{Proposition}
\theoremstyle{definition}

\newcommand\bigwhere[2]{\left\{#1:\ \begin{aligned}#2\end{aligned}\right\}}

\title{Sums of three and four squarefull numbers}
\author[C. Bernert]{Christian Bernert}
\address{Mathematisches Institut, Universität Bonn, Endenicher Allee 60, 53115 Bonn, Germany}
\email{bernert@math.uni-bonn.de}

\author[Y. Diao]{Yijie Diao}
\address{ISTA, Am Campus 1, 3400 Klosterneuburg, Austria}
\email{yijie.diao@ist.ac.at}

\date{\today}

\begin{document}

\begin{abstract}
    We show that the number of primitive squarefull solutions $(x,y,z)$ to the equation $x+y+z=0$ with $|x|,|y|,|z| \le B$ is asymptotic to $c_3B^{1/2}$ as $B \to \infty$, proving a conjecture of Browning and Van Valckenborgh.
    We obtain a similar result for sums of four squarefull numbers with non-square product.
\end{abstract}

\maketitle

\tableofcontents

\section{Introduction}

Recall that a non-zero integer $n$ is called \emph{squarefull} if for all primes $p$ with $p \mid n$ we have $p^2 \mid n$.
We denote by $\Sc \subset \ZZ_{\ne 0}$ the set of squarefull integers and $\Sc_+ \subset \Sc$ its subset of positive squarefull integers.
Clearly $\Sc_+$ contains the positive squares and it is also easy to show that $|\Sc_+ \cap \{1,2,\dots,N\}| \sim \frac{\zeta(3/2)}{\zeta(3)} N^{1/2}$ (see Erd\H{o}s and Szekeres~\cite{es35}), so one might expect $\Sc_+$ to behave somewhat similarly to the set of squares in many arithmetic problems.

Sums of two squares enjoy a rigid algebraic structure.
In particular, it is a classical result of Landau~\cite{lan08} that the number of such positive integers less than $x$ is asymptotic to $Kx/\sqrt{\log x}$, where $K \approx 0.764$ is the Landau--Ramanujan constant.
By Jacobi's formula, each such number $n$ is represented in $O_{\varepsilon}(n^{\varepsilon})$ ways for any $\varepsilon>0$.

It is natural to ask whether analogous results hold for sums of two positive squarefull numbers.
Erd\H{o}s~\cite{erdos76} conjectured that the number of positive integers less than $x$ so represented is also of order $x/\sqrt{\log x}$.
Odoni~\cite{odoni81} disproved this conjecture and Blomer~\cite{blomer05} showed that $x/(\log x)^{\alpha+o(1)}$ positive integers less than $x$ are sums of two positive squarefull numbers, where $\alpha=1-2^{-1/3} \approx 0.206$.
For sharper bounds see Blomer and Granville~\cite[Corollary~2]{bg06}.

Strong bounds for the representation number
\[r_+(n):=\#\{(s_1,s_2) \in \Sc_+^2: s_1+s_2=n\}\]
remained elusive until recently.
In \cite[Theorem~A]{jar26} it was observed that a special case of Vojta's truncated conjecture, established by OpenAI in \cite[Theorem~A]{oai26}, yields the bound
\begin{equation}\label{eq:rep_bd}
r_+(n)\ll_\varepsilon n^\varepsilon
\end{equation}
for any $\varepsilon>0$ and all $n\ge1$, answering a question of Erd\H{o}s~\cite{erdos76}.

This opens the door to studying sums of more squarefull numbers as we now describe.
In connection with Campana points, Poonen~\cite{poo06} asked whether the number of primitive solutions of $x+y=z\le B$ with $x,y,z\in\Sc_+$ is of order $B^{1/2}$.
He also asked about the connection with sums of two squarefull numbers.
For variants with higher multiplicities of the prime factors of $x,y,z$ see Browning and Verzobio~\cite{bv26}.
More generally, one may ask how often $k$ squarefull integers of absolute value at most $B$ add up to zero.
There are $\asymp_k B^{k/2}$ choices for the summands and $O_k(B)$ possible values for their sum.
One might therefore expect the number of primitive solutions to be of order $B^{k/2-1}$.
For $k \ge 5$, Van Valckenborgh~\cite[Theorem~1.1]{vv12} proved that this number is asymptotic to $c_kB^{k/2-1}$ for some $c_k>0$.

Our main result gives asymptotic formulas for the remaining cases $k=3$ and $k=4$.
For $B\ge1$, let us denote
\[
N_3(B):=\#\{\bs\in\Sc^3:\gcd(s_1,s_2,s_3)=1,\ \max_i |s_i|\le B,\ s_1+s_2+s_3=0\}.
\]
When $k=4$, the heuristic predicts a count of order $B$, whereas there are already $\gg B\log B$ primitive solutions for which $s_1s_2s_3s_4$ is a perfect square, as observed by Browning and Yamagishi~\cite[Theorem~1.2]{by21}.
We therefore restrict to solutions with non-square product and put
\[
N_4(B):=\#\bigwhere{\bs\in\Sc^4}{
&\gcd(s_1,s_2,s_3,s_4)=1,\ \max_i |s_i|\le B,\\
&s_1+s_2+s_3+s_4=0,\ s_1s_2s_3s_4\ne\square}.
\]

\begin{theorem}
    We have the asymptotic formulas
    \[
    N_3(B)=c_3B^{1/2}+O(B^{1/2-\delta})
    \quad\text{and}\quad
    N_4(B)=c_4B+O(B^{1-\delta})
    \]
    for some $\delta>0$ with the leading constants $c_3,c_4>0$ described below.
\end{theorem}

For $k=3$, Browning and Van Valckenborgh~\cite{bvv12} established the lower bound $N_3(B)\ge (c_3+o(1))B^{1/2}$ together with the upper bound $N_3(B)\ll B^{3/5}(\log B)^{12}$.
Zhao~\cite{zhao25} reduced the exponent of $\log B$ to $9$.
The upper bound was improved recently to $N_3(B) \ll_{\varepsilon} B^{3/5-3/1555+\varepsilon}$ by Heath-Brown~\cite[Theorem~1.1]{hb26}, even without the primitivity condition.
Note that \eqref{eq:rep_bd} immediately implies the upper bound $N_3(B)\ll_\varepsilon B^{1/2+\varepsilon}$ as we may rewrite the equation as $x+y=z$ with $x,y,z \in \Sc_+$ and sum the bound $r_+(z) \ll_\varepsilon B^{\varepsilon}$ over the $\ll B^{1/2}$ possible values of $z$.
Very recently, van Rijn~\cite[Theorem~1.2]{vr26} obtained the same asymptotic formula for $N_3(B)$.

For $k=4$, Shute~\cite[Theorem~1.1]{shute21} stated the expected asymptotic formula $N_4(B)\sim c_4B$.
However, there is a gap in his proof of the fourth moment estimate.
In Appendix~\ref{sec:four} we explain how this gap arises and how to fill it.

To describe the leading constants, write each $s_i$ uniquely as $x_i^2y_i^3$ with $x_i>0$ and $y_i$ squarefree.
This gives a family of quadrics $\sum_i y_i^3x_i^2=0$.
For $k=3,4$ and $\by\in\ZZ_{\ne0}^k$ put $\Delta=y_1\cdots y_k$ and, for each prime $p$, let
\[
\sigma_p(\by)=\lim_{r\to\infty}p^{-(k-1)r}
\#\big\{\bx\bmod p^r:\textstyle p^r\mid\sum_i y_i^3x_i^2,\ p\nmid\gcd_i(x_iy_i)\big\}.
\]
With this notation we have
\[
\begin{aligned}
c_3&=\frac{3\pi}{4}\sum_{\substack{\by\in\NN^3\\ \Delta\ \mathrm{squarefree}}}
\frac{\prod_p\sigma_p(y_1,y_2,-y_3)}{\Delta^{3/2}}\approx 16.09,\\
c_4&=\frac1{16}\sum_{\substack{\by\in\ZZ_{\ne0}^4\\y_i\ \mathrm{squarefree}\\\Delta\ne\square}}
\frac{\sigma_\infty(\beps)\prod_p\sigma_p(\by)}{|\Delta|^{3/2}}\approx 87.15,
\end{aligned}
\]
where $\beps=(\operatorname{sgn}(y_1),\dots,\operatorname{sgn}(y_4))$ and $\sigma_\infty(\beps)$ is the real density in \cite[(4.1)]{shute21}.

\noindent\emph{Remark.}
With similar techniques, it is possible to prove an asymptotic formula $R_3(n)=\mathfrak{S}(n) \cdot n^{1/2}+O(n^{1/2-\delta})$ for the number $R_3(n)$ of representations of a positive integer $n$ as a sum of three positive squarefull numbers, using the results of \cite{blomer04} on uniform representations by ternary quadratic forms as a substitute for Proposition~\ref{prop:small_y}. In this case, the leading constant $\mathfrak{S}(n)$ depends on the arithmetic structure of $n$ and oscillates logarithmically as $n$ varies. We thank Valentin Blomer for pointing this out to us.

\subsection*{Acknowledgements.} We would like to thank Tim Browning and Matteo Verzobio for introducing us to this problem and for helpful discussions.

\subsection*{AI disclosure}

This paper is entirely written by the authors. 
We used Claude Opus 5.5 to check our ideas in the early stages, to proof-read the manuscript in the later stages and to compute $c_3$ and $c_4$ numerically.

\section{A sparsity result for squarefull numbers}

The key input in our proof is the following generalization of \eqref{eq:rep_bd}, allowing for negative summands.

\begin{prop}\label{prop:keyinput}
    For $B>0$ and $n \in \ZZ \setminus \{0\}$, let
    \[r_B(n):=\#\{(s_1,s_2) \in \Sc^2: |s_i| \le B, s_1+s_2=n\}.\]
    Then, uniformly in $n$ and $B$, we have
    \[r_B(n) \ll_{\varepsilon} B^{\varepsilon}\]
    for any $\varepsilon>0$.
\end{prop}

Note that $r_B(n)=0$ unless $|n| \le 2B$, which we may therefore assume to be the case in the proof.
Also note that Proposition~\ref{prop:keyinput} includes the previous bound \eqref{eq:rep_bd} as $r_+(n) \le r_n(n)$ for $n\ge1$.

\begin{proof}
    By symmetry we may restrict to the case where $n>0$ and $|s_1| \ge |s_2|$ so that certainly $s_1>0$.

    Write $s_1=x^2y^3$ and $s_2=z^2w^3$ with positive integers $x,z$ and squarefree $y,w$. From the theory of quadratic number fields, we know that for fixed $y,w$, the number of solutions $(x,z)$ to
    \[x^2y^3+z^2w^3=n\]
    with $x,z \le B$ is $O_{\varepsilon}(B^{\varepsilon})$, uniformly in $y,w$.

    Indeed, if $w>0$, this is a norm equation in the imaginary quadratic field $\mathbb{Q}(\sqrt{-yw})$ and has $\ll \tau(ny)$ many solutions.
    If $w<0$, then the equation either factorizes over $\mathbb{Q}$, in which case it has $\ll\tau(ny)$ solutions, or it reduces to a Pell equation of discriminant $-4yw$ in which case it has $\ll \tau(ny)\log(2B)$ solutions.

    Put $y'=y/\gcd(y,n)$ and $w'=w/\gcd(w,n)$.
    Since $y/y'$ and $w/w'$ divide $n$, there are at most $\tau(n)^2$ choices for $y,w$ for fixed $y',w'$.
    Thus, for fixed $\kappa \in (0,1)$, the number of solutions with $|y'|,|w'| \le B^{\kappa}$ is $O_\varepsilon(B^{2\kappa+\varepsilon})$.

    Now fix an integer $k>3/\kappa$ and consider the set $U$ of fractions $s_1/n$ (for $w>0$) or $n/s_1$  (for $w<0$) corresponding to solutions with $\max(|y'|,|w'|) > B^{\kappa}$. Each such fraction yields at most two choices for $s_1$ and hence $s_2$. For $(u_1,\dots,u_k) \in U^k$, we obtain a primitive triple $(a_i,b_i,c_i)$ of positive integers with $a_i+b_i=c_i$ and $u_i=a_i/c_i$. Denote the corresponding $y',w'$ by $y_i',w_i'$. 

    We will apply the following version of Vojta's truncated conjecture (see \cite[(2.1)]{jar26}).
    For any rational $0<\eta<\kappa/6$, we have
    \begin{equation}\label{eq:vojta}
        \prod_{i=1}^k c_i \ll_{\eta,k} \operatorname{rad}\left(\prod_{i=1}^k a_i b_i c_i\right)^{1+\eta}
    \end{equation}
    unless the tuple $(a_1/c_1,\dots,a_k/c_k)$ is contained in a fixed proper Zariski closed subset $Z$ of $(\mathbb P^1)^k$.

    Now it is easy to see that $U^k \subset Z$ implies $|U| \ll_Z 1$ (see e.g. \cite[Lemma~2.1]{jar26}). Otherwise, for $(u_1,\dots,u_k)\in U^k\setminus Z$, \eqref{eq:vojta} implies
    \[
    \prod_{i=1}^k c_i \ll_{\eta,k} \left(n\prod_{i=1}^k\frac{c_i}{|y_i'w_i'|^{1/2}}\right)^{1+\eta}.
    \]
    Indeed, each prime dividing $n$ occurs at most once in the radical.
    If $p\nmid n$ divides $a_ib_ic_i$, it divides exactly one of $s_1,s_2$ in the $i$th solution, so $p^2\mid |s_1s_2|/|y_i'w_i'|$ and the part of this coprime to $n$ is at most $c_i^2/|y_i'w_i'|$.
    
    Rearranging and using $c_i \le 2B$, we obtain
    \[
    \prod_{i=1}^k |y_i'w_i'|^{1/2}\ll_{\eta,k} n\left(\prod_{i=1}^k c_i\right)^{\eta/(1+\eta)}\ll B^{1+k\eta}.
    \]
    However, this contradicts our assumption $|y_i'w_i'|>B^\kappa$ for all $i$ when $B$ is sufficiently large, since $k\kappa/2>1+k\eta$.

    We have thus shown that for any fixed $0<\kappa<1$, we have $r_B(n) \ll_{\kappa,\varepsilon} B^{2\kappa+\varepsilon}$.
    As $\kappa$ can be chosen arbitrarily small, this proves our claim.
\end{proof}

\noindent\emph{Remark.}
    It is certainly not surprising that an $abc$ type result can be a powerful tool to study Diophantine equations of this kind. However, the standard $abc$ conjecture is not enough to give interesting bounds on $r_B(n)$ or $r_+(n)$. The crucial new idea coming from \cite{jar26} therefore is to apply Vojta's conjecture on $(\mathbb{P}^1)^k$ instead of just $\mathbb{P}^1$ (which would correspond to $abc$). The saving then comes down to noting that $n$ appears in all tuples and hence only contributes once to the radical. 

\section{The asymptotic formula for $N_3(B)$}

To prove the asymptotic formula for $N_3(B)$, it suffices to count primitive solutions $(s_1,s_2,s_3) \in \Sc_+^3$ with $s_1+s_2=s_3 \le B$.
We write $s_i=x_i^2y_i^3$ with positive integers $x_i,y_i$ where $y_i$ is squarefree.
Primitivity is equivalent to $\gcd(x_1y_1,x_2y_2,x_3y_3)=1$ and implies that $y_1y_2y_3$ is squarefree.
Fix a parameter $1\le P<B$ and write
\[
N_3(B)=6\bigl(N_{<}(B)+N_{>}(B)\bigr),
\]
where $N_{<}(B)$ counts the number of solutions with $y_1,y_2,y_3 \le P$ and $N_{>}(B)$ counts those where at least one $y_i$ exceeds $P$.

To estimate $N_{<}(B)$, we follow Browning and Van Valckenborgh~\cite{bvv12} in counting points on the conics obtained by fixing $y_1,y_2,y_3$. This part is independent of the new ingredients.

\begin{prop}\label{prop:small_y}
    We have
    \[N_{<}(B)=\frac{c_3}{6}B^{1/2}+O_\varepsilon(P^{18}B^{1/4+\varepsilon}+B^{1/2}P^{-1/2+\varepsilon}).\]
\end{prop}

\begin{proof}
    We first show that for fixed $(y_1,y_2,y_3)$ with $\Delta=y_1y_2y_3$ squarefree, the number of positive solutions to the ternary quadratic equation
    \[x_1^2y_1^3+x_2^2y_2^3=x_3^2y_3^3\le B,\qquad \gcd(x_1y_1,x_2y_2,x_3y_3)=1\]
    is $c_{\by} B^{1/2}+O_\varepsilon(P^{15}B^{1/4+\varepsilon})$ uniformly in $y_i \le P$.
    As in \cite[Section~3]{bvv12}, use inclusion-exclusion at the primes dividing $\Delta$, keeping primitivity elsewhere.
    In the term weighted by $\mu(d)$ for $d\mid \Delta$ write $x_i=dm u_i/\gcd(d,y_i)$ with $\bu$ primitive and all prime factors of $m$ dividing $\Delta$.
    Apply \cite[Theorem~1.1]{sof14} to the resulting conic with coefficients of absolute value $a_i=y_i^3/\gcd(d,y_i)^2\le P^3$, norm $\max_i\sqrt{a_i}|u_i|$ and height $H=B^{1/2}/(dm)$.
    We omit $O(1)$ primitive points with a zero coordinate and divide by eight for signs.
    The error $O(P^{15}H^{1/2}\log(2B))$ holds also for $H<2$ by comparison at $H=2$, and insoluble conics contribute zero.
    The errors sum since $\sum_{m\mid \Delta^\infty}m^{-1/2}=\prod_{p\mid \Delta}(1-p^{-1/2})^{-1}\ll_\varepsilon \Delta^\varepsilon$.

    The factor $d$ in the real density $2\pi d/\Delta^{3/2}$ cancels the factor $1/d$ in $H$.
    At $p\mid \Delta$ the $m$-sum restores the unrestricted density by the factor $(1-1/p)^{-1}$.
    For $p\mid y_i$ the terms with $p\mid d$ then subtract the density with $p\mid x_j$ for both $j\ne i$, since the substitution has index $p^2$ and extracts $p^2$ from the form.
    This gives precisely the summand $c_{\by}$ in \cite[Section~2.4]{bvv12}, with $c_{(1,1,1)}=1/\pi$.
    Since $c_{\by}\ll_\varepsilon \Delta^{-3/2+\varepsilon}$, extending the sum to all $\by$ costs $O_\varepsilon(B^{1/2}P^{-1/2+\varepsilon})$.
\end{proof}

To estimate $N_{>}(B)$, we use Proposition~\ref{prop:keyinput} to bound the number of solutions where one $s_i$ is fixed.

\begin{prop}\label{prop:large_y}
    We have
    \[N_{>}(B) \ll_\varepsilon \frac{B^{1/2+\varepsilon}}{P^{1/2}}.\]
\end{prop}

\begin{proof}
    It suffices to consider the cases where $y_1>P$ or $y_3>P$.

    If $y_3>P$, then for each fixed $(x_3,y_3)$, the equation has at most $r_+(x_3^2y_3^3) \ll_\varepsilon B^{\varepsilon}$ solutions by \eqref{eq:rep_bd}.
    But since $x_3 \le \frac{B^{1/2}}{y_3^{3/2}}$, the number of choices for $(x_3,y_3)$ is
    \[\ll \sum_{y >P} \frac{B^{1/2}}{y^{3/2}} \ll \frac{B^{1/2}}{P^{1/2}}\]
    and the claimed bound follows.

    If $y_1>P$, we repeat the argument, now using the bound on $r_B(x_1^2y_1^3)$ from Proposition~\ref{prop:keyinput} instead of \eqref{eq:rep_bd} since $s_3-s_2=s_1$.
\end{proof}

The asymptotic formula for $N_3(B)$ now follows from Proposition~\ref{prop:small_y} and Proposition~\ref{prop:large_y} by taking $P=B^\theta$ with $0<\theta<1/72$ and then $\varepsilon$ sufficiently small.
Here $c_3$ is 6 times the constant in \cite[(2--12)]{bvv12} since all six admissible sign patterns contribute equally.

\appendix

\section{The asymptotic formula for $N_4(B)$}\label{sec:four}

In this appendix we identify gaps in Shute's proof of the asymptotic formula for $N_4(B)$, explain why they arise and show how to fill them.

Write $s_i=x_i^2y_i^3$ with $y_i$ squarefree and put $\Delta=y_1\cdots y_4$.
Shute~\cite[Section~4]{shute21} applies the circle method to the quadric $\sum_i y_i^3x_i^2=0$ for fixed $\by$.
Since his estimate requires a bound on the product $\Delta^3$ of the coefficients, we follow \cite[Section~5]{shute21} and treat $|\Delta|>P$ separately, taking $P=B^{4/245}$.

For $X,Y\ge1$ let
\[
M_4(X,Y):=\#\{(\bx,\by):s_1+s_2=s_3+s_4,\ 0<|x_i|\le X,\ 0<|y_i|\le Y\}.
\]
For $|\Delta|>P$, Shute~\cite[Proposition~3.2]{shute21} uses H\"older's inequality to reduce the count of solutions of $\sum_i s_i=0$ in the boxes $0<|x_i|\le X_i$, $0<|y_i|\le Y_i$ to the fourth moment estimate \cite[(3.4)]{shute21}
\begin{equation}\label{eq:fourth}
M_4(X,Y)\ll_\varepsilon X^{2+\varepsilon}Y^{8/3+\varepsilon}.
\end{equation}
Shute treats $x_i=\pm x_j$ for $i\ne j$ separately but applies Cauchy--Schwarz to the full fourth moment in \cite[(3.6)]{shute21}.
Thus the diagonal $x_1=\pm x_2$, $y_1=y_2$ in $x^2(y_1^3-y_2^3)=y^3(x_1^2-x_2^2)$ cannot be discarded in \cite[(3.7)]{shute21}.

By using Proposition~\ref{prop:keyinput}, we can prove and even improve \eqref{eq:fourth}.

\begin{prop}
    For $X,Y\ge1$ and any $\varepsilon>0$ we have
    \[M_4(X,Y)\ll_\varepsilon (XY)^{2+\varepsilon}.\]
\end{prop}

\begin{proof}
    Let $R(n)$ denote the number of quadruples $(x_1,y_1,x_2,y_2)$ with $s_1+s_2=n$ subject to the above conditions.
    Since each $s_i$ determines $|x_i|$ and $y_i$, we have $R(0)\ll XY$ and $R(n)\le 4r_{X^2Y^3}(n)$ for $n\ne0$.
    Applying Proposition~\ref{prop:keyinput} with $\varepsilon/3$ in place of $\varepsilon$, we obtain
    \[
    M_4(X,Y)=\sum_{n\in\ZZ}R(n)^2
    \ll_\varepsilon (XY)^2+(XY)^\varepsilon\sum_{n\in\ZZ}R(n)
    \ll_\varepsilon (XY)^{2+\varepsilon}.\qedhere
    \]
\end{proof}

By \eqref{eq:fourth}, $|\Delta|>P$ contributes $\ll_\varepsilon B^{1+\varepsilon}P^{-1/12}$ as in \cite[Proposition~3.1]{shute21}.
For $|\Delta|\le P$, Shute's inclusion-exclusion in \cite[(5.3)]{shute21} involves a sum over $s_0\mid\gcd_i x_i$ with weight $\mu(s_0)$.
If $p$ divides every $x_i$ and exactly one $y_i$, the terms with $s_0=1$ in \cite[(5.4)]{shute21} already cancel, but $s_0=p$ contributes a further $-1$.
We therefore require $\gcd(s_0,\Delta)=1$.
At $p\mid\Delta$ we need only exclude solutions with $p\mid x_i$ for all $i$ with $p\nmid y_i$.
This gives $\sigma_p(\by)$ as in \cite[Lemma~5.5]{shute21}.

It is also worth noting that in \cite[(5.6)]{shute21} the bound on the product $A$ of the coefficients must be checked at height $B/s_0^2$.
For $s_0\le P$ we have $|A|\le P^9\le (B/s_0^2)^{4/7}$ as required by \cite[Theorem~4.2]{shute21}.
The resulting factor $s_0^{-41/21-\varepsilon}$ in the error term makes \cite[(5.8)]{shute21} summable in $s_0$.
For $s_0>P$ we fix $s_1/s_0^2,s_2/s_0^2$ in $\ll B/s_0^2$ ways.
Since $s_1+s_2\ne0$ by $\Delta\ne\square$, Proposition~\ref{prop:keyinput} gives $\ll_\varepsilon B^\varepsilon$ choices for $s_3,s_4$.
Summing gives $O_\varepsilon(B^{1+\varepsilon}/P)$ solutions.
The same bound for the main terms follows from the proof of \cite[Lemma~5.3]{shute21}.
With these revisions, \cite[Section~5]{shute21} gives the correct asymptotic formula for $N_4(B)$ with leading constant $c_4$.

\bibliographystyle{alpha}

\bibliography{bibliography}

\end{document}